\documentclass[11pt,leqno]{amsart}
\usepackage[T1]{fontenc}
\usepackage{lmodern}
\usepackage{amsmath,amssymb,amsthm}
\usepackage[a4paper,hmargin=1.03in,vmargin=1.04in,headheight=14pt,headsep=18pt]{geometry}
\usepackage{microtype}
\usepackage[nocompress]{cite}
\usepackage[unicode,hidelinks,bookmarksnumbered=true]{hyperref}
\hypersetup{pdftitle={Interior estimates for inhomogeneous Hessian quotient equations},
  pdfsubject={Interior second derivative estimates and log-Lipschitz continuity},
  pdfauthor={Jian Lu, Jin Yan}}
\usepackage{bookmark}
\newtheorem{theorem}{Theorem}[section]
\newtheorem{proposition}[theorem]{Proposition}
\newtheorem{lemma}[theorem]{Lemma}
\theoremstyle{remark}

\numberwithin{equation}{section}
\newcommand{\R}{\mathbb R}
\newcommand{\arx}[1]{\href{https://arxiv.org/abs/#1}{arXiv:#1}}
\DeclareMathOperator{\diag}{diag}
\DeclareMathOperator{\Lip}{Lip}
\title[Interior estimates for Hessian quotients]{Interior estimates for inhomogeneous\\ Hessian quotient equations}

\author{Jian Lu}
\address[Jian Lu]{School of Mathematics and Statistics,
Nanjing University of Science and Technology, Nanjing 210094, China}
\email{lj-tshu04@163.com}

\author{Jin Yan}
\address[Jin Yan]{Institute of Mathematics, Academy of Mathematics and Systems Science,
Chinese Academy of Sciences, 55 Zhongguancun East Road, Beijing 100190, China}
\email{yanjin@amss.ac.cn}

\thanks{The author Lu was supported by
	Natural Science Foundation of China (12671241), and by
	Fundamental Research Funds for Central Universities (30926WZCT202601009).
}


\begin{document}
\begin{abstract}
We prove interior second derivative estimates for \(k\)-admissible
solutions of the Hessian quotient equations \(\sigma_k(D^2u)/\sigma_l(D^2u)=f(x)\), where \(1\le l<k\leq n\), \(k-l=1\) or \(2\), and \(f\) is positive and log-Lipschitz continuous. By combining a three-point maximum principle with a lower bound for the linearisation of \(\sigma_k/\sigma_{k-1}\) in arbitrary directions, we obtain the estimates without differentiating the equation. We also show that the logarithmic exponent \(1\) in the modulus of continuity \(r\log(e/r)\) is optimal.
\end{abstract}
\maketitle

\section{Introduction}\label{sec:intro}

The two-point maximum principle has long been used to obtain
moduli of continuity for solutions of elliptic and parabolic
equations. For the related method of doubling variables in the
theory of viscosity solutions, we refer to Crandall, Ishii and
Lions \cite[\S3]{CIL}. For applications of two-point functions
in geometric analysis, see the surveys of Andrews \cite{Andrews}
and Brendle \cite{Brendle}.

Recently, Hung, Liu and Trudinger \cite{HLT} developed a
three-point version of this principle to obtain interior second
derivative estimates for the quadratic Hessian equation with
Dini continuous data. By comparing difference quotients along
the same line, they avoided differentiating the equation.

In this paper, we adapt the three-point maximum principle to the
Hessian quotient equation
\begin{equation}\label{eq:pde}
 \frac{\sigma_k(D^2u)}{\sigma_l(D^2u)}=f(x)\quad\text{in } B_1,
 \qquad 1\le l<k\leq n,\quad k-l=1\ \text{or}\ 2,
\end{equation}
where \(B_1\) is the unit ball in \(\R^n\) and \(f\) is positive.
Here \(\sigma_j\) denotes the \(j\)th elementary symmetric function
of the eigenvalues of a symmetric matrix. We say that
\(u\in C^2(B_1)\) is \(k\)-admissible if
\begin{equation*}
 D^2u\in\Gamma_k=\{A:\sigma_j(A)>0,\ j=1,\ldots,k\}
 \quad\text{in }B_1.
\end{equation*}

We first recall some interior estimates for the quadratic Hessian
equation. In dimension three, Warren and Yuan \cite{WY} established
the interior second derivative estimate for admissible solutions
of \(\sigma_2(D^2u)=1\). Qiu \cite{Qiu} extended their result to
general positive \(C^2\) right-hand sides \(f(x,u,Du)\).
In arbitrary dimensions, Guan and Qiu \cite{GQ} obtained the
estimate for \(\sigma_2(D^2u)=f(x,u,Du)\) under the additional
assumption that \(\sigma_3(D^2u)>-A\) for some constant \(A>0\).
For \(\sigma_2(D^2u)=1\), Shankar and Yuan \cite{SY1} established
the estimate under semiconvexity. An important ingredient in the subsequent developments was Qiu's doubling lemma \cite[Lemma~4]{Qiu}. By the maximum principle, Qiu showed that an upper bound for \(\Delta u\) on a small ball can be propagated to a larger concentric ball.

Recently, a major breakthrough was made by Shankar and Yuan
\cite{SY2}, who established the interior estimate for
\(\sigma_2(D^2u)=1\) in dimension four under \(2\)-admissibility
alone. A key step was to derive a refinement of Qiu's doubling
estimate from an almost Jacobi inequality for \(\log\Delta u\),
in which the coefficient of the gradient term may degenerate. In their compactness argument, they adapted the methods of
Evans and Gariepy \cite[\S6.4]{EG} and Chaudhuri and Trudinger
\cite{CT} to establish Alexandrov's almost everywhere twice
differentiability of the limiting viscosity solution.
Together with Savin's small perturbation theorem \cite{Savin},
this yielded a uniform Hessian bound on a small ball, which
was then propagated to the origin by the doubling estimate.
Their method also applied in higher dimensions under the
additional condition \(\lambda_{\min}(D^2u)\ge-c(n)\Delta u\).
Fan \cite{Fan} extended their results to positive \(C^{1,1}\)
right-hand sides \(f(x,u,Du)\). More recently, Li and Wu \cite{LWs} established the estimate for \(\sigma_2(D^2u)=1\) in all dimensions by combining their nonlinear comparison method with a variant of Qiu's doubling argument \cite{Qiu} and a Pogorelov estimate. For a direct maximum principle proof of the corresponding doubling estimate, see the appendix of \cite{QYSC}. Qiu and Yan \cite{QYSC} established interior curvature estimates for the graphical scalar curvature equation in all dimensions \(n\ge3\) by combining Li and Wu's nonlinear comparison method with a two-point version of Qiu's doubling argument and a two-point Pogorelov estimate.

We now turn to the Hessian quotients in \eqref{eq:pde}.
For \(k=n\), Lu \cite{Lu} proved interior second derivative estimates
for \(k-l=1,2\) with positive \(C^{1,1}\) right-hand sides \(f(x,u)\)
and constructed singular convex solutions for \(k-l\ge3\).
For general \(k\) and \(k-l=1,2\), Lu and Tsai \cite{LT} reduced
the estimate for convex solutions to a concavity inequality.
Tsai \cite{Tsai} proved such an inequality for \(k-l=1\).
Li and Wu \cite{LW1} treated both cases and obtained the
estimate for convex solutions with positive
\(C^{1,1}\) data \(f(x,u)\). Dong and Zhang \cite{DZ}
proved the estimate under semiconvexity for positive \(C^2\) data
\(f(x,u)\).

For constant right-hand sides, Qiu and Yan \cite{QY} proved the estimate in all dimensions for \(k-l=1,2\) under \(k\)-admissibility alone. They used a doubling estimate to propagate the separation between the solution and a comparison function obtained by solving a nonlinear Dirichlet problem. This separation allowed them to apply a Pogorelov estimate. See also \cite{MY, Wu, LW2} for related results.

For variable right-hand sides, Zhou \cite{Zhou} studied
\(\sigma_3/\sigma_1=\psi(x)^2\) in dimensions three and four via a
generalised special Lagrangian equation. For smooth positive \(\psi\), the estimate depends on \(\psi\) only through its Lipschitz norm and a positive lower bound. For \(\sigma_2/\sigma_1=f(x,u)\), Jiao and Sui \cite{JS} proved estimates with \(C^{1,1}\) data for admissible solutions in dimension three and for semiconvex solutions in higher
dimensions. For \(\sigma_2/\sigma_1=f(x)\), Ji and Liang
\cite[Theorem~1.1]{JL} assumed \(f\in C^2\) and semiconvexity of
the solution. Their estimate depends on \(f\) only through its
Lipschitz norm and a positive lower bound.

In this paper, we extend the interior estimate of \cite{QY,LW2} to
positive log-Lipschitz continuous \(f(x)\) for all the quotients
in \eqref{eq:pde}.

\begin{theorem}\label{thm:interior}
Let \(1\le l<k\leq n\) with \(k-l=1\) or \(2\), and let
\(u\in C^2(B_1)\) be a \(k\)-admissible solution of \eqref{eq:pde}
with \(|Du|\le K_0\) in \(B_1\). Suppose \(f\ge f_0>0\) and
\(\Lip f\le D_0\). Then
\begin{equation}\label{eq:bound}
 \sup_{B_{1/2}}|D^2u|\le C,
\end{equation}
where \(C\) depends only on \(n,k,l,K_0,f_0\) and \(D_0\).
The estimate also holds if the Lipschitz condition is replaced by
\begin{equation}\label{eq:log}
 |f(x)-f(y)|\le D_0\,r\log(e/r),\qquad
 x,y\in B_1,\quad 0<r=|x-y|\le\tfrac14 .
\end{equation}
\end{theorem}

For the quadratic Hessian equation \(\sigma_2(D^2u)=f(x)\),
Chen, Jian, Tu and Zhou \cite[Theorem~1.1]{CJTZ} proved that
convex viscosity solutions are locally \(C^2\) in all dimensions
if \(f\) is Lipschitz continuous and \(\inf f>0\).
Chen, Zhou and Zhu \cite{CZZ} recently established interior
Schauder estimates for admissible solutions in arbitrary
dimensions with positive \(C^\alpha\) right-hand sides,
\(0<\alpha<1\).
Hung, Liu and Trudinger \cite[Theorem~1.1]{HLT} obtained
interior second derivative estimates for
\(\sigma_2(D^2u)=f(x,u,Du)\) under a Dini condition in \(x\)
and Lipschitz conditions in \(u\) and \(Du\), with positive
lower and upper bounds on \(f\).

For the Hessian quotient equation
\(\sigma_2/\sigma_1=f(x)\), however, even H\"older continuity
of \(f\) is insufficient. Indeed, for each \(0<\alpha<1\),
the smooth approximations in \cite[\S6, (6.1)]{JL} have
right-hand sides uniformly bounded in \(C^{0,\alpha}\),
while the second derivatives at the origin are unbounded.

The question is how far one can relax Lipschitz continuity within
the family of moduli \(r\log^p(C_p/r)\). Adapting the construction
of Ji and Liang \cite[Theorem~1.4]{JL}, we show that the exponent
in \eqref{eq:log} cannot be increased for any of the quotients
in \eqref{eq:pde}.

\begin{theorem}\label{thm:sharp}
Let \(k,l\) be as in \eqref{eq:pde}, \(p>1\) and \(C_p=e^{p+2}\).
There exist smooth strictly convex solutions \(u_\varepsilon\) of
\eqref{eq:pde} with smooth right-hand sides \(f_\varepsilon\),
\(0<\varepsilon<1\), such that
\begin{equation*}
 \sup_\varepsilon\big(\|u_\varepsilon\|_{C^1}+
 \|f_\varepsilon\|_\infty\big)<\infty,\qquad
 \inf_{\varepsilon,\,x\in B_1} f_\varepsilon(x)>0,\qquad
 |D^2u_\varepsilon(0)|\longrightarrow\infty
 \quad\text{as }\varepsilon\downarrow0.
\end{equation*}
Moreover,
\begin{equation}\label{eq:badmod}
 |f_\varepsilon(x)-f_\varepsilon(y)|\le D_p\,r\log^p(C_p/r),
 \qquad x,y\in B_1,\quad 0<r=|x-y|\le\tfrac14 ,
\end{equation}
where \(D_p\) is independent of \(\varepsilon\).
\end{theorem}

We now outline the proof of Theorem~\ref{thm:interior}.
Following Hung, Liu and Trudinger \cite[\S2]{HLT}, we consider
a weighted second difference of \(u\) at three collinear points
\(x,y,z\), with a localisation term depending only on the
middle point \(x\). At a positive maximum of the three-point
function, we use the reflected variation in \cite[(2.36)]{HLT}.
Let \(\nu\) be the direction of the segment joining \(y\) and \(z\),
and \(K\) the reflected weighted average of the Hessians at these
two endpoints. We obtain
\begin{equation*}
 \nu^TK\nu\le\omega'(d),\qquad
 K+h\nu\otimes\nu\le D^2u(x)+2\kappa dI,
\end{equation*}
where \(d=|y-z|\), \(\kappa\) is a positive constant and
\(h>0\) depends on the choice of the increasing concave
function \(\omega\).

For \(k-l=1\), the key is to obtain a lower bound for
\begin{equation*}
 q(K+h\nu\otimes\nu)-q(K),\qquad
 q=\frac{\sigma_k}{\sigma_{k-1}}.
\end{equation*}
Qiu and Yan \cite[Lemma~2.1]{QY} established an inverse square
lower bound for the linearisation of \(q\) in each eigendirection
in terms of the corresponding eigenvalue. In our setting,
however, the direction \(\nu\) is determined by the three points
and need not be an eigenvector of \(K\). Moreover, the first
inequality above controls only the quadratic form \(\nu^TK\nu\)
in this direction. Starting from \cite[(2.7)]{QY}, we derive
a lower bound for the linearisation of \(q\) in an arbitrary
unit direction \(\nu\) in terms of \(q(K)\) and
\((\nu^TK\nu)^+\) alone.

For \(k-l=2\), we use the identity
\begin{equation}\label{eq:liftintro}
 q(\diag(A,g))=g
 \quad\text{if}\quad \sigma_k(A)=g^2\sigma_{k-2}(A),
 \qquad A\in\Gamma_k,\quad g>0,
\end{equation}
as in \cite[(2.28)]{LW1}. When \(f=1\), Qiu and Yan
\cite[\S8]{QY} reduced the problem to the case \(k-l=1\)
by considering \(u(x)+t^2/2\) in one higher dimension.
For variable \(f\), we perform the reduction directly at
the level of the Hessian matrices, thereby avoiding
differentiation of \(f\).

In both cases, after normalisation, we integrate the directional
estimate to obtain a lower bound of order \(h/\omega'(d)^2\)
for the increase in the quotient. We then choose \(\omega\)
so that this increase dominates both the oscillation of the
right-hand side and the localisation error. This rules out a positive maximum of the three-point function, and the desired estimate follows by letting \(y\) and \(z\) approach \(x\) from opposite sides.

The paper is organized as follows. In Section~\ref{sec:algebra},
we establish a directional estimate for the linearised operator.
In Section~\ref{sec:geometry}, we introduce the three-point
function and derive the matrix inequality needed for the
comparison of the quotients in Section~\ref{sec:compare}.
In Section~\ref{sec:estimate}, we prove Theorem~\ref{thm:interior}.
Finally, in Section~\ref{sec:sharp}, we construct a family of
smooth strictly convex solutions to show that the logarithmic
exponent in \eqref{eq:log} is optimal.

\section{An estimate for the linearised operator}\label{sec:algebra}

In this section, for \(N\times N\) symmetric matrices
\(A\in\Gamma_k\), we write
\begin{equation*}
  q(A)=\frac{\sigma_k(A)}{\sigma_{k-1}(A)},\qquad
  q^{ij}(A)=\frac{\partial q}{\partial a_{ij}}(A).
\end{equation*}
As usual, \(a^+=\max\{a,0\}\).

\begin{proposition}\label{prop:direction}
For any unit vector $\nu$ we have
\begin{equation}\label{eq:direction}
 \sum_{i,j}q^{ij}(A)\nu_i\nu_j
 \ge \frac{c}{\big(1+(\nu^TA\nu)^+/q(A)\big)^2},
 \qquad c=\frac{N}{k(N-k+1)} .
\end{equation}
In particular, if $q(A)\ge1$, then
\begin{equation}\label{eq:normalized}
 \sum_{i,j}q^{ij}(A)\nu_i\nu_j
 \ge \frac{c}{\big(1+(\nu^TA\nu)^+\big)^2}.
\end{equation}
\end{proposition}

\begin{proof}
We recall that $\Gamma_j$ is convex and $\sigma_j^{1/j}$ is concave
on $\Gamma_j$ \cite{CNS,Garding}. In particular, $A+B\in\Gamma_k$
whenever $A\in\Gamma_k$ and $B\ge0$. We also recall that $q$ is
elliptic and concave on $\Gamma_k$ \cite{CNS}. Moreover, we have
\begin{equation}\label{eq:trace}
 \sum_i q^{ii}(A)=N-k+1-(N-k+2)q(A)
       \frac{\sigma_{k-2}(A)}{\sigma_{k-1}(A)}
 \le N-k+1 .
\end{equation}

To prove \eqref{eq:direction}, we first choose coordinates such that $A=\operatorname{diag}\{\lambda_1,\ldots,\lambda_N\}$ is diagonal. Write $\lambda|i$ for the vector obtained by deleting $\lambda_i$. By Newton's inequality, we have
\begin{equation}\label{eq:newton}
 \begin{aligned}
 \sigma_{k-1}(A)^2 q^{ii}(A)
 &=\sigma_{k-1}(\lambda|i)^2
   -\sigma_{k-2}(\lambda|i)\sigma_k(\lambda|i)\\
 &\ge\left(1-\frac{(k-1)(N-k)}{k(N-k+1)}\right)
      \sigma_{k-1}(\lambda|i)^2
 =c\,\sigma_{k-1}(\lambda|i)^2 .
 \end{aligned}
\end{equation}
We now consider an arbitrary unit vector \(\nu\). Choose an
orthonormal basis with \(\nu\) as its first vector and let \(C\)
be the matrix obtained by deleting the first row and column of
\(A\) in this basis. In these coordinates, adding
\(t\nu\otimes\nu\) to \(A\) changes only its first diagonal
entry. Expanding the principal minors containing this entry
along their first row, we obtain
\begin{equation*}
 \sigma_j(A+t\nu\otimes\nu)
 =\sigma_j(A)+t\sigma_{j-1}(C).
\end{equation*}
Computing the coefficient of $t$ for $j=k$
in the original diagonal coordinates, we find that
\[
 \sigma_{k-1}(C)=\sum_i\nu_i^2\sigma_{k-1}(\lambda|i).
\]
Hence by \eqref{eq:newton} and the Schwarz inequality,
\begin{equation}\label{eq:weighted}
 \sum_{i,j}q^{ij}(A)\nu_i\nu_j
 \ge c\sum_i\nu_i^2
 \left(\frac{\sigma_{k-1}(\lambda|i)}{\sigma_{k-1}(A)}\right)^2
 \ge c\left(\frac{\sigma_{k-1}(C)}{\sigma_{k-1}(A)}\right)^2 .
\end{equation}

It remains to estimate the last ratio. By the ellipticity of $q$ and the above expansion, we have
\begin{align*}
 0&\le\left.\frac{d}{dt}q(A+t\nu\otimes\nu)\right|_{t=0}\\
 &=\left.\frac{d}{dt}
 \frac{\sigma_k(A)+t\sigma_{k-1}(C)}
      {\sigma_{k-1}(A)+t\sigma_{k-2}(C)}\right|_{t=0}\\
 &=\frac{\sigma_{k-1}(C)-q(A)\sigma_{k-2}(C)}
         {\sigma_{k-1}(A)}.
\end{align*}
It follows that
\[
 q(A)\sigma_{k-2}(C)\le\sigma_{k-1}(C).
\]
To compare \(\sigma_{k-1}(A)\) with \(\sigma_{k-1}(C)\),
we shall eliminate the mixed entries of \(A\) by averaging
with its reflection in \(\nu^\perp\). Temporarily choose orthonormal coordinates with $\nu=e_1$ and write
\[
 A=\begin{pmatrix}
 \nu^TA\nu & b^T\\
 b & C
 \end{pmatrix}.
\]
Let $R=\diag(-1,1,\ldots,1)$ denote the reflection in $\nu^\perp$.
Then
\[
 RAR=\begin{pmatrix}
 \nu^TA\nu & -b^T\\
 -b & C
 \end{pmatrix},
 \qquad
 \frac{A+RAR}{2}=\diag(\nu^TA\nu,C).
\]
Since $A$ and $RAR$ have the same eigenvalues, by the concavity
of $\sigma_{k-1}^{1/(k-1)}$ we have
$$
 \sigma_{k-1}^{1/(k-1)}\left(\frac{A+RAR}{2}\right)
 \ge \frac12\sigma_{k-1}^{1/(k-1)}(A)
     +\frac12\sigma_{k-1}^{1/(k-1)}(RAR)=\sigma_{k-1}^{1/(k-1)}(A).
$$
Hence, using $\sigma_{k-2}(C)\ge0$ and
$q(A)\sigma_{k-2}(C)\le\sigma_{k-1}(C)$, we obtain
\begin{equation}\label{eq:pinch}
 \begin{aligned}
 \sigma_{k-1}(A)
 &\le \sigma_{k-1}\big(\diag(\nu^TA\nu,C)\big)\\
 &=\sigma_{k-1}(C)+(\nu^TA\nu)\sigma_{k-2}(C)\\
 &\le \sigma_{k-1}(C)+(\nu^TA\nu)^+\sigma_{k-2}(C)\\
 &\le \sigma_{k-1}(C)
 \left(1+\frac{(\nu^TA\nu)^+}{q(A)}\right).
 \end{aligned}
\end{equation}
Together with \eqref{eq:weighted} this proves \eqref{eq:direction},
and \eqref{eq:normalized} follows immediately.
\end{proof}

\section{The three-point function}\label{sec:geometry}

In this section, we introduce a three-point function to estimate
the second derivatives of $u$ at the origin. We assume that $u$ is
a $C^2$ function in a neighbourhood of $\overline B_1$ and that
$|Du|\le M$ in $B_1$, where $M\ge1$.

\subsection{Localization}
Let $x,y,z$ be three collinear points in $\overline B_1$ with $x$
strictly between $y$ and $z$. Write
\[
 y=x+s\nu,\qquad z=x-t\nu,\qquad
 |\nu|=1,\quad s,t>0,\quad d=s+t=|y-z|\le\tfrac14 .
\]
Following \cite[(2.2)]{HLT}, we consider the function
\begin{equation}\label{eq:three}
 Z(x,y,z)=\frac{tu(y)+su(z)}{d}-u(x)
          -\frac{st}{2d}\big(\omega(d)+\kappa|x|^2\big),
 \qquad \kappa=8M .
\end{equation}
Here $\omega\in C^1([0,1/4])\cap C^2((0,1/4])$ is increasing and
concave, with $\omega(0)=0$ and $\omega(1/4)>4M$. The precise form of $\omega$ will be specified in \S\ref{sec:estimate}.

Suppose first that $Z\le0$. For any unit vector $\nu$, taking
$x=0$ and $s=t=r$ in \eqref{eq:three}, we obtain
\[
 \frac{u(r\nu)+u(-r\nu)-2u(0)}{r^2}
 \le\frac{\omega(2r)}{2r}.
\]
Letting $r\to0$, we conclude that
\[
 u_{\nu\nu}(0)\le\omega'(0).
\]

Suppose now that $Z$ is positive somewhere. Since
\[
 \left|\frac{tu(y)+su(z)}d-u(x)\right|\le\frac{2Mst}{d},
\]
$Z$ extends continuously by zero to $st=0$. It therefore attains a positive maximum on the compact set of triples
with $s,t\ge0$. At this maximum
\[
 \omega(d)+\kappa|x|^2<4M,
\]
so $d<1/4$ and $|x|<1/\sqrt2$. As $1/\sqrt2+1/4<1$, both $y$
and $z$ lie in $B_1$. Thus the maximum is attained at an interior triple.

\subsection{Variations at a maximum}
By a rotation of coordinates, we may assume that $\nu=e_1$ at the
maximum. Let $R=\diag(-1,1,\ldots,1)$ be the reflection in the plane
perpendicular to $e_1$. The following lemma compares $D^2u(x)$ with the reflected weighted average of the Hessians at the two endpoints,
\[
 K=R\left(\frac{tD^2u(y)+sD^2u(z)}{d}\right)R.
\]
\begin{lemma}\label{lem:reflection}
At a positive maximum of $Z$, we have
\begin{equation}\label{eq:reflection}
 K_{11}\le\omega'(d),\qquad
 K+2\left(\frac{\omega(d)}d-\omega'(d)\right)e_1\otimes e_1
 \le D^2u(x)+2\kappa d I .
\end{equation}
\end{lemma}

\begin{proof}
We first fix $x,z$, and then vary $y$ along the line.
As $Z_s=0$ at the maximum, we have
\[
 0\ge dZ_{ss}=(dZ)_{ss}
 =t\left(u_{11}(y)-\omega'(d)-\tfrac{s}{2}\omega''(d)\right).
\]
By concavity of $\omega$, we see $u_{11}(y)\le\omega'(d)$. Similarly, varying $z$,
we obtain $u_{11}(z)\le\omega'(d)$. This proves the first inequality.

To prove the second inequality, we keep \(x\) and the ratio \(s/t\) fixed and
vary the vector \(w=y-z\). Then \(s/d\) and \(t/d\) are
constant, and
\begin{equation*}
 y=x+\frac{s}{d}w,\qquad z=x-\frac{t}{d}w,\qquad d=|w|.
\end{equation*}
Since \(D_w d=e_1\) at the maximum, differentiating
\eqref{eq:three} with respect to \(w\), we obtain
$$
 0=D_wZ
 =\frac{st}{d^2}\big(Du(y)-Du(z)\big)-\frac{st}{2d^2}
 \big(\omega(d)+d\omega'(d)+\kappa|x|^2\big)e_1.
$$
Hence
\begin{equation}\label{eq:gradient}
 Du(y)-Du(z)
 =\frac12\big(\omega(d)+d\omega'(d)+\kappa|x|^2\big)e_1.
\end{equation}

Finally, for any $\xi\in\R^n$, we consider the reflected variation
of \cite[(2.36)]{HLT},
\[
 x\mapsto x+\varepsilon\xi,\qquad
 y\mapsto y+\varepsilon R\xi,\qquad z\mapsto z+\varepsilon R\xi .
\]
Since $R\xi-\xi=-2\xi_1e_1$, the three points remain collinear,
$d$ is unchanged and
\[
 s\mapsto s-2\varepsilon\xi_1,\qquad
 t\mapsto t+2\varepsilon\xi_1 .
\]
Differentiating twice at $\varepsilon=0$, we obtain
\begin{align*}
 0\ge \frac{d^2 Z}{d\varepsilon^2}\bigg|_{\varepsilon=0}
 &=\xi^T(K-D^2u(x))\xi
   +\frac{4\xi_1}{d}\big(Du(y)-Du(z)\big)\cdot R\xi\\
 &\quad+\frac{4\xi_1^2}{d}\big(\omega(d)+\kappa|x|^2\big)
 -\frac{\kappa}{d}\big(4(s-t)\xi_1 x\cdot\xi+st|\xi|^2\big).
\end{align*}
Substituting \eqref{eq:gradient} and completing the square, we conclude that
\begin{align*}
 0&\ge \xi^T(K-D^2u(x))\xi
    +2\xi_1^2\left(\frac{\omega(d)}d-\omega'(d)\right)\\
 &\quad+\frac{\kappa}{d}\left(2|\xi_1x-(s-t)\xi|^2
             -\big(2(s-t)^2+st\big)|\xi|^2\right).
\end{align*}
Since $2(s-t)^2+st=2d^2-7st\le2d^2$, the second inequality in
\eqref{eq:reflection} follows.
\end{proof}

\section{Comparison of the quotients}\label{sec:compare}

In this section, we combine the matrix inequality in
Lemma~\ref{lem:reflection} with Proposition~\ref{prop:direction}
to derive an estimate for \(\omega\) at a positive maximum of \(Z\).
We assume throughout this section that \(u\) satisfies the hypotheses of
\S\ref{sec:geometry} and is a \(k\)-admissible solution of
\eqref{eq:pde}. For simplicity of notation, we set
\begin{equation*}
 b=k-l,\qquad g=f^{1/b},\qquad N=n+b-1.
\end{equation*}
Since $k\leq n\leq N$, we may apply Proposition~\ref{prop:direction}
in dimension $N$, where $N-k+1=n-l$.

For $b=1$, we have $q(D^2u)=g$. For $b=2$, we need a one-sided
version of \eqref{eq:liftintro}. If $A\in\Gamma_k$ and $r>0$, then
$\diag(A,r)\in\Gamma_k$. Moreover,
\begin{equation}\label{eq:lift}
 q(\diag(A,r))-r=
 \frac{\sigma_k(A)-r^2\sigma_{k-2}(A)}
      {\sigma_{k-1}(A)+r\sigma_{k-2}(A)} .
\end{equation}
Consequently, when $b=2$, for each $w\in B_1$ we have
\begin{equation}\label{eq:level}
 q(\diag(D^2u(w),r))\ge r\quad\text{for }0<r\le g(w),
 \qquad\text{with equality at }r=g(w).
\end{equation}

The two inequalities in \eqref{eq:reflection} play different
roles in the comparison of the quotients. While the second
allows us to increase the first diagonal entry of \(K\),
the first enables us to estimate the resulting increase in
the quotient from below by means of
Proposition~\ref{prop:direction}. More precisely, we have
the following proposition.
\begin{proposition}\label{prop:comparison}
Suppose $g\ge1$ and
\[
 |g(w)-g(w')|\le D\rho(|w-w'|),\qquad
 w,w'\in B_1,\quad |w-w'|\le\tfrac14,
\]
where \(D\ge0\) is a constant and \(\rho:[0,1/4]\to[0,\infty)\) is nondecreasing. At a positive maximum of $Z$,
if
\begin{equation}\label{eq:h}
 \omega'(d)\ge1,\qquad
 0<h\le\min\left\{\omega'(d),\,2\left(\frac{\omega(d)}d-\omega'(d)\right)\right\},
\end{equation}
then we have
\begin{equation}\label{eq:key}
 \frac{ch}{6\omega'(d)^2}\le D\rho(d)+2\kappa(n-l)d ,
 \qquad c=\frac{N}{k(n-l)} .
\end{equation}
\end{proposition}

\begin{proof}
Let \(r=\min\{g(x),g(y),g(z)\}\). By the assumptions on \(g\),
we have \(r\ge1\) and
\begin{equation*}
 0\le g(x)-r\le D\rho(d).
\end{equation*}

For \(b=1\), let \(A=D^2u(x)\) and \(B=K\). Then \(q(A)=g(x)\).
By the concavity of \(q\), we have
\begin{equation*}
 q(B)\ge\frac{t}{d}q(D^2u(y))+\frac{s}{d}q(D^2u(z))
 =\frac{tg(y)+sg(z)}{d}\ge r.
\end{equation*}

For \(b=2\), let
\begin{equation*}
 A=\diag(D^2u(x),g(x)),\qquad B=\diag(K,r).
\end{equation*}
By \eqref{eq:level}, \(q(A)=g(x)\). Since \(r\le g(y)\) and
\(r\le g(z)\), we also have
\begin{equation*}
 q(\diag(D^2u(y),r))\ge r,\qquad
 q(\diag(D^2u(z),r))\ge r.
\end{equation*}
Since the two matrices have the same last diagonal entry \(r\),
their weighted average is
\begin{align*}
 &\frac{t}{d}\diag(D^2u(y),r)
 +\frac{s}{d}\diag(D^2u(z),r)\\
 &\qquad=\diag\left(\frac{tD^2u(y)+sD^2u(z)}{d},r\right).
\end{align*}
Conjugating the latter matrix by \(\diag(R,1)\), we obtain
\(B=\diag(K,r)\). Hence, by the concavity of \(q\) again, we have
\begin{align*}
 q(B)
 &=q\left(\diag\left(\frac{tD^2u(y)+sD^2u(z)}{d},r\right)\right)\\
 &\ge\frac{t}{d}q(\diag(D^2u(y),r))
    +\frac{s}{d}q(\diag(D^2u(z),r))\ge r.
\end{align*}

As $r\le g(x)$, it follows from \eqref{eq:reflection} and \eqref{eq:h}
that in dimension $N$,
\[
 B_{11}\le\omega'(d),\qquad
 B+h e_1\otimes e_1\le A+2\kappa d I .
\]
By monotonicity and \eqref{eq:trace}, we have
\[
 q(B+h e_1\otimes e_1)\le q(A+2\kappa d I)
 \le g(x)+2\kappa(n-l)d .
\]
For $0\le\tau\le h$, we have $q(B+\tau e_1\otimes e_1)\ge r\ge1$.
Hence by \eqref{eq:normalized},
\begin{align*}
 q(B+h e_1\otimes e_1)-r
 &\ge \int_0^h \frac{c\,d\tau}{(1+\omega'(d)+\tau)^2}\\
 &=\frac{ch}{(1+\omega'(d))(1+\omega'(d)+h)}
 \ge\frac{ch}{6\omega'(d)^2},
\end{align*}
where the last inequality follows from \eqref{eq:h}.
Combining the two estimates proves \eqref{eq:key}.
\end{proof}

\section{Proof of the interior estimate}\label{sec:estimate}

\begin{proof}[Proof of Theorem~\ref{thm:interior}]
For $x_0\in B_{1/2}$, let
\[
 m=f_0^{1/b},\qquad v(z)=\frac4m u(x_0+z/2),\qquad
 M=1+\frac{2K_0}m,\qquad \kappa=8M .
\]
Then $v$ is $C^2$ in a neighbourhood of $\overline B_1$,
$|Dv|\le M$ and $D^2v(z)=D^2u(x_0+z/2)/m$. By homogeneity, \(v\) satisfies
\begin{equation*}
 \frac{\sigma_k(D^2v)}{\sigma_l(D^2v)}
 =g^b(z)\quad\text{in }B_1,
\end{equation*}
where \(g(z)=f(x_0+z/2)^{1/b}/m\ge1\). Let \(z,z'\in B_1\) and \(d=|z-z'|\le1/4\). Since \(f\ge f_0>0\)
and \(m=f_0^{1/b}\), by the mean value theorem we have
\begin{align*}
 |g(z)-g(z')|
 &\le\frac{f_0^{1/b-1}}{bm}
 \left|f\left(x_0+\frac z2\right)
      -f\left(x_0+\frac{z'}2\right)\right|\\
 &=\frac{1}{bf_0}
 \left|f\left(x_0+\frac z2\right)
      -f\left(x_0+\frac{z'}2\right)\right|.
\end{align*}
If \(\Lip f\le D_0\), it follows that
\begin{equation*}
 |g(z)-g(z')|\le\frac{D_0}{2bf_0}d.
\end{equation*}
Under \eqref{eq:log}, we have instead
\begin{equation*}
 |g(z)-g(z')|
 \le\frac{D_0}{bf_0}\frac d2\log\frac{2e}{d}
 \le\frac{D_0}{bf_0}d\log\frac ed.
\end{equation*}
Thus we may apply Proposition~\ref{prop:comparison} to \(v\) with
\begin{equation}\label{eq:rho}
 (\rho(d),D)=
 \begin{cases}
 (d,D_0/(2bf_0)), &\text{if } \Lip f\le D_0,\\
 (d\log(e/d),D_0/(bf_0)), &\text{under \eqref{eq:log}}.
 \end{cases}
\end{equation}

It remains to choose \(\omega\) so as to contradict
\eqref{eq:key} at a positive maximum of \(Z\) for \(v\).
Since \(d\le\rho(d)\), the right-hand side of \eqref{eq:key}
is bounded above by $\big(D+2\kappa(n-l)\big)\rho(d)$. Thus it suffices to choose \(\omega\) such that
\eqref{eq:h} holds with
\begin{equation*}
 h=\beta\rho(d)\omega'(d)^2
\end{equation*}
for a sufficiently large constant \(\beta\).

To this end, we observe that
\begin{equation*}
 \frac{\omega(d)}d-\omega'(d)
 =-\frac1d\int_0^d t\omega''(t)\,dt.
\end{equation*}
This suggests choosing \(\omega\) to satisfy
\begin{equation*}
 -t\omega''(t)=\beta\rho(t)\omega'(t)^2,
 \qquad\text{or equivalently}\qquad
 \left(\frac1{\omega'}\right)'(t)
 =\beta\frac{\rho(t)}t.
\end{equation*}
Accordingly, we set
\begin{equation}\label{eq:profile}
 \beta=1+\frac6c\big(D+2\kappa(n-l)\big),\qquad
 H(d)=\int_0^d\frac{\rho(t)}t\,dt,\qquad\omega(d)=\int_0^d\frac{dt}{\alpha+\beta H(t)},
\end{equation}
where $\alpha>0$ is to be chosen. For the two moduli in \eqref{eq:rho}, we have $H(d)=d$ and $H(d)=d(\log(e/d)+1)$, respectively. In both cases $H(d)\ge\rho(d)\ge d$ and
\[
 \int_0^\delta\frac{dt}{H(t)}=\infty\qquad (0<\delta\le1/4).
\]
Since $\beta\ge2$, we may choose $\delta\le1/4$ so that
$\beta H(\delta)=1/2$. By monotone convergence we can now fix
$0<\alpha\le1/2$ sufficiently small such that $\omega(\delta)>4M$.

The function $\omega$ is increasing, concave and satisfies the
conditions in \S\ref{sec:geometry}. If $Z$ has a positive maximum,
then $\omega(d)<4M$, so $d<\delta$ and $\omega'(d)\ge1$. We take
\[
 h=\beta\rho(d)\omega'(d)^2 .
\]
Since $H(d)\ge\rho(d)$, we have $h\le\omega'(d)$. Furthermore,
$-t\omega''(t)=\beta\rho(t)\omega'(t)^2$. Integrating by parts,
we obtain
\begin{equation}\label{eq:gain}
 \begin{aligned}
 2\left(\frac{\omega(d)}d-\omega'(d)\right)
 &=-\frac2d\int_0^d t\omega''(t)\,dt
   =\frac{2\beta}d\int_0^d\rho(t)\omega'(t)^2\,dt\\
 &\ge\frac{2\beta}d\omega'(d)^2\int_0^d\frac td\,\rho(d)\,dt=h .
 \end{aligned}
\end{equation}
Here we used the concavity of $\rho$ and $\omega$, and $\rho(0)=0$.
Thus \eqref{eq:h} holds. By \eqref{eq:key} and $d\le\rho(d)$,
\[
 \frac{c\beta}6\,\rho(d)
 \le D\rho(d)+2\kappa(n-l)d
 \le\big(D+2\kappa(n-l)\big)\rho(d),
\]
contrary to the choice of $\beta$ in \eqref{eq:profile}.

We have proved $Z\le0$. By the observation in \S\ref{sec:geometry},
$v_{\nu\nu}(0)\le\omega'(0)=1/\alpha$ for every unit vector $\nu$. Hence $|D^2u(x_0)|\le mn/\alpha$, independently of $x_0$.

For Lipschitz continuous \(f\), we have \(\rho(d)=H(d)=d\).
Since \(\beta H(\delta)=1/2\), it follows that
\(\delta=1/(2\beta)\) and
\begin{equation*}
 \omega(\delta)
 =\int_0^{1/(2\beta)}\frac{dt}{\alpha+\beta t}
 =\frac1\beta\log\left(1+\frac1{2\alpha}\right).
\end{equation*}
Thus, choosing \(\alpha=\tfrac12\exp(-4\beta M)\), we obtain
\begin{equation*}
 \omega(\delta)
 =\frac1\beta\log\big(1+\exp(4\beta M)\big)>4M.
\end{equation*}
Consequently,
\begin{equation}\label{eq:explicit}
 \sup_{B_{1/2}}|D^2u|
 \le\frac{mn}{\alpha}
 =2mn\exp(4\beta M).\qedhere
\end{equation}
\end{proof}

\section{Sharpness of the logarithmic modulus}\label{sec:sharp}
In this section, we show that the exponent of the logarithm in
\eqref{eq:log} cannot be increased, even for smooth strictly convex
solutions. For this purpose, we adapt the construction of Ji and
Liang \cite[Theorem~1.4]{JL}.
\begin{proof}[Proof of Theorem~\ref{thm:sharp}]
Let $p>1$, $C_p=e^{p+2}$ and
\[
 \rho_p(r)=r\log^p(C_p/r)\quad (0<r\le2),\qquad \rho_p(0)=0 .
\]
As $\log(C_p/r)>p+1$, differentiation shows that $\rho_p$ is
increasing and concave. Since $p>1$, we have
\begin{equation}\label{eq:reciprocal}
 \int_0^1\frac{dr}{\rho_p(r)}
 =\int_{p+2}^\infty\frac{dt}{t^p}
 =\frac{(p+2)^{1-p}}{p-1}<\infty .
\end{equation}
Moreover, the Dini integral 
$$\int_0^1\rho_p(r)\,dr/r
=C_p\int_{p+2}^\infty t^p e^{-t}\,dt
$$
is also finite.

For $0<\varepsilon<1$, let
$w_\varepsilon(t)=\rho_p(\sqrt{t^2+\varepsilon^2})$ with $|t|\le1$.
Writing $x=(x_1,x')$, we take
\begin{equation}\label{eq:example}
 u_\varepsilon(x)=\int_0^{x_1}\frac{x_1-t}{w_\varepsilon(t)}\,dt
                  +\frac12|x'|^2 .
\end{equation}
Then we have $D^2u_\varepsilon=\diag(w_\varepsilon(x_1)^{-1},1,\ldots,1)$,
so $u_\varepsilon$ is smooth and strictly convex. 

Since $w_\varepsilon(t)\ge\rho_p(|t|)$, by \eqref{eq:reciprocal}, we have
\[
 |\partial_1u_\varepsilon(x)|
 \le\int_0^{|x_1|}\frac{dt}{\rho_p(t)}
 \le\frac{(p+2)^{1-p}}{p-1}.
\]
As $u_\varepsilon(0)=0$, the $C^1$ norms are uniformly bounded.
On the other hand,
\[
 \partial_{11}u_\varepsilon(0)
 =\frac1{\varepsilon\log^p(C_p/\varepsilon)}
 \longrightarrow\infty\quad\text{as }\varepsilon\downarrow0 .
\]

It remains to verify the estimates for $f_\varepsilon$. Multiplying
the numerator and denominator of the quotient by $w_\varepsilon(x_1)$,
we obtain
\begin{equation}\label{eq:F}
 f_\varepsilon(x)=F(w_\varepsilon(x_1)),\qquad
 F(w)=\frac{\binom{n-1}{k-1}+\binom{n-1}{k}w}
             {\binom{n-1}{l-1}+\binom{n-1}{l}w}.
\end{equation}
As $l\ge1$, the denominator is positive
even at $w=0$.
Thus $F$ is smooth and strictly positive on $[0,\rho_p(2)]$, and
$f_\varepsilon$ is bounded above and away from zero uniformly in
$\varepsilon$.

By concavity and $\rho_p(0)=0$, we have
$|\rho_p(a)-\rho_p(b)|\le\rho_p(|a-b|)$ for $a,b\in[0,2]$.
Since $t\mapsto\sqrt{t^2+\varepsilon^2}$ has Lipschitz constant at
most one, it follows that
\[
 |w_\varepsilon(t)-w_\varepsilon(s)|\le\rho_p(|t-s|).
\]
Hence \eqref{eq:badmod} holds with $D_p=\max_{[0,\rho_p(2)]}|F'|$.

Finally, $\binom{n-1}{j}/\binom{n-1}{j-1}=(n-j)/j$ decreases strictly
with $j$, so $F'(0)<0$. Letting $\varepsilon$ tend to zero first,
we see that
\[
 \lim_{\varepsilon\downarrow0}
 |f_\varepsilon(re_1)-f_\varepsilon(0)|
 =|F(\rho_p(r))-F(0)|\sim |F'(0)|\rho_p(r)
 \quad\text{as }r\downarrow0 .
\]
Since $\rho_p(r)/(r\log(e/r))\to\infty$, the functions $f_\varepsilon$
have no common log-Lipschitz bound.
\end{proof}

\noindent\textbf{AI disclosure.}
The authors used ChatGPT to assist in preparing this manuscript.
All AI-assisted content was carefully revised by the authors. 
The authors take full responsibility for the entire manuscript.

\end{document}